\documentclass[12pt]{article}
\usepackage[T1]{fontenc}
\IfFileExists{stmaryrd.sty}{\usepackage{stmaryrd}}{}
\usepackage{lmodern}
\usepackage{diagbox}
\usepackage{mathtools}
\usepackage{amssymb,amsmath,amsthm}
\usepackage{graphicx}
\usepackage{mathrsfs}
\usepackage{verbatim}
\usepackage{xcolor}
\usepackage{amsfonts}
\usepackage{epsfig}
\usepackage{graphics}
\usepackage{epstopdf}
\usepackage{multicol}
\usepackage{lscape}
\usepackage{latexsym}
\usepackage{float}
\usepackage{tikz}
\usetikzlibrary{arrows.meta,decorations.markings}
\usepackage[backgroundcolor=green!50!white,textsize=tiny]{todonotes}
\usepackage{authblk}

\usepackage{array,booktabs,longtable}
\usepackage{enumitem}
\usepackage{needspace}
\usepackage{microtype}
\usepackage[hidelinks]{hyperref}
\usepackage{doi}

\def\beq{\begin{equation}}
\def\eeq{\end{equation}}

\theoremstyle{plain}
\newtheorem{mainthm}{Theorem}
\newtheorem{thm}{Theorem}[section]

\newtheorem{lemma}[thm]{Lemma}
\newtheorem{prop}[thm]{Proposition}

\newtheorem{cor}[thm]{Corollary}

\newtheorem{prob}{Problem}

\theoremstyle{definition}

\newtheorem{example}{Example}

\theoremstyle{remark}
\newtheorem{remark}{Remark}

\newcommand{\Rtwo}[1]{#1}

\newcommand{\ddoi}[1]{\href{https://doi.org/#1}{\nolinkurl{#1}}}

\newcommand{\mdef}[1]{\textit{#1}}

\newcommand{\defect}{\xi_D}
\DeclareMathOperator{\sgn}{sgn}

\newcommand{\tour}{\mathcal E}

\numberwithin{equation}{section}
\allowdisplaybreaks[2]
\setlist[enumerate]{itemsep=.35em,topsep=.5em}
\hypersetup{pdftitle={The Maximum Orientable Genus of an Eulerian Digraph},
  pdfauthor={Yichao Chen},
  pdfsubject={A formula for the maximum orientable genus of an Eulerian digraph in terms of two Eulerian circuits},
  pdfkeywords={digraph embedding, maximum genus, Eulerian circuit, directed circuit decomposition, upper-embeddability}}

\begin{document}

\title{The Maximum Orientable Genus of~an~Eulerian~Digraph}
\author{Yichao Chen\thanks{Partially supported by the NNSFC under Grant No. 12271392}\\
School of Mathematics\\
Suzhou University of Science and Technology\\
Suzhou 215009, China\\
Email:~chengraph@163.com\\ \vskip 0.2cm
}
\date{December 16, 2026}
\maketitle

\begin{center}
\end{center}

\begin{abstract}
In this paper, we obtain a formula for the maximum genus of an
Eulerian digraph in terms of pairs of Eulerian circuits.
As a consequence, we characterize upper-embeddable digraphs.
We also derive a similar formula when the clockwise faces
are prescribed. As an application, we determine the maximum
genus of a vertex-amalgamation of Eulerian digraphs.

\end{abstract}

\section{Introduction}\label{s:intro}

\subsection{Digraphs}

For a graph $G$, let $V(G)$ and $E(G)$ denote its vertex set and
edge set, respectively. We denote the number of edges and the number
of vertices of $G$ by $e(G)$ and $v(G)$, respectively.

Let $D$ be a digraph with vertex set $V(D)$ and arc set $A(D)$.
Similarly, we denote the number of arcs and the number of vertices
of $D$ by $a(D)$ and $v(D)$, respectively.
An arc $a=\overrightarrow{uv}$ is an \mdef{out-arc} at $u$ and an
\mdef{in-arc} at $v$. If $u=v$, then $a$ is a \mdef{self-arc}.
Two arcs having the same tail and the same head are called
\mdef{parallel arcs}. In this paper, self-arcs and parallel arcs are
allowed. We distinguish the arcs of $D$ and the two ends of each
self-arc.

The outdegree and the indegree of a vertex $v$ are denoted by
$\operatorname{out}(v)$ and $\operatorname{in}(v)$, respectively.
A digraph $D$ is connected if its underlying graph is connected.
 Throughout this paper, $D$ is a finite connected digraph
with $a(D)\geq 1$.

A \mdef{directed circuit} is a nonempty closed directed trail.
It may pass through a vertex more than once, but it traverses
each of its arcs only once.
An \mdef{Eulerian circuit} of $D$ is a directed circuit that
traverses each arc of $D$ exactly once. We call $D$
\mdef{Eulerian} if it has an Eulerian circuit.
It is well known that $D$ is Eulerian if and only if
$\operatorname{out}(v)=\operatorname{in}(v)$ for every
$v\in V(D)$.

Henceforth, we assume that $D$ is Eulerian.
The \mdef{Betti number} of $D$ is that of its underlying
graph, namely $\beta(D)=a(D)-v(D)+1$. Let
$d_v=\operatorname{out}(v)=\operatorname{in}(v)$. Then
\[
   \beta(D)-1=\sum_{v\in V(D)}(d_v-1).
\]
In particular, $D$ is $4$-regular if $d_v=2$
for every $v\in V(D)$.
\subsection{Directed embeddings}

Let $S_g$ be the closed orientable surface of genus $g$.
A \mdef{directed embedding} $\sigma$ of $D$ on $S_g$ is a cellular
embedding of its underlying graph such that the boundary of each face
is a directed circuit. We shall call a directed embedding simply an
embedding.

Fix an orientation of $S_g$ and trace the boundaries of all the faces
in the same sense. Each arc is traversed in its given direction on
one face and in the opposite direction on the other. We call these two faces a \mdef{clockwise
face} and an \mdef{anticlockwise face}, respectively, or a $c$-face
and an $a$-face for short. When an $a$-face is written as a directed
circuit, we reverse its boundary walk.

If an embedding of $D$ on $S_g$ has $p$ $c$-faces
and $q$ $a$-faces, then Euler's formula gives
\begin{equation}\label{e:euler}
 2g=\beta(D)+1-p-q.
\end{equation}
Let $\gamma_m(D)$ and $\gamma_M(D)$ denote the minimum and maximum
genera of $D$, respectively. Bonnington, Conder, Morton and McKenna
proved the following result for loopless digraphs with $d_v\geq2$ at every vertex.

\begin{mainthm}\label{t:continuity}\cite[Proposition~2.3]{BCMM}
For any integer $k$ satisfying
$\gamma_m(D)\leq k\leq\gamma_M(D)$, there exists an embedding of
$D$ on $S_k$.
\end{mainthm}

Their proof applies here as well. At a vertex with $d_v=1$ the
rotation is unique. Even with self-arcs, any two alternating rotations
are related by interchanges of two incoming or two outgoing ends.
At each step both $p$ and $q$ change by one, so the genus changes
by at most one.

Since $p,q\geq1$, \eqref{e:euler} gives
$\gamma_M(D)\leq\lfloor(\beta(D)-1)/2\rfloor$. We call $D$
\mdef{upper-embeddable} if equality holds, that is, if $D$ has an
embedding with two faces for odd $\beta(D)$ or three faces for
even $\beta(D)$ \cite{BCMM}.

\subsection{The maximum genus of a graph}

For a connected graph $G$, the Betti number is $\beta(G)=e(G)-v(G)+1$.
For a spanning tree $T$ of $G$, let $\xi(G,T)$ be the number of
components of $G-E(T)$ having an odd number of edges. Xuong proved
the following theorem.
\begin{mainthm}\label{t:xuong}\cite{Xuong}
Let $G$ be a connected graph and let
$\xi(G)=\min_T\xi(G,T)$, where $T$ ranges over all spanning
trees of $G$. Then the maximum genus of $G$ is
\[
       \gamma_M(G)=\frac{\beta(G)-\xi(G)}{2}.
\]
\end{mainthm}

A connected graph $G$ is upper-embeddable if
$\gamma_M(G)=\lfloor\beta(G)/2\rfloor$. Thus $G$ is
upper-embeddable if and only if there exists
a spanning tree $T$ such that at most one component of $G-E(T)$ has
an odd number of edges. Such a spanning tree is called a
\mdef{splitting tree} of $G$. Furst, Gross and McGeoch~\cite{FGM}
gave a polynomial-time algorithm for finding a maximum genus
embedding of a graph.

In 2002, Bonnington, Conder, Morton and McKenna~\cite{BCMM}
raised the following problem.

\begin{prob}\label{q:split}
Characterize upper-embeddable digraphs. Is there a result for
digraphs analogous to the splitting tree theorem for graphs?
\end{prob}

Ellingham and Ellis-Monaghan~\cite{EE} asked for a formula
for $\gamma_M(D)$ and for the complexity of computing it.
For connected orientable $3$-graphs,
Bonnington~\cite{Thesis} obtained a related
formula by minimizing, over all pinch sets $A$, the number
of red-yellow bigons containing an odd number of edges of $A$. As observed by Ellingham and Ellis-Monaghan~\cite{Dense},
the relative maximum genus formulas of Bonnington~\cite{Bon} and
Archdeacon, Bonnington and \v{S}ir\'a\v{n}~\cite{ABS} apply when
the $c$-faces are prescribed. In particular, one may prescribe an
Eulerian circuit as the only $c$-face. The maximum genus may then
depend on the choice of the circuit, as shown in Section~\ref{s:mixed}.

\subsection{Main results}\label{s:main}

Throughout this paper, we read Eulerian circuits cyclically
and compose permutations from right to left.

Motivated by the labeling of arcs used by Chen and Fang~\cite{CF}
in their study of the genus distributions of bipartite Eulerian
digraphs, we introduce the following notation. Let $I_v$ and $O_v$ denote the sets of in-arcs and out-arcs
at a vertex $v$ of $D$, respectively. Let $P$ be an Eulerian
circuit of $D$. For each $a\in I_v$, let $P_v(a)$ be the
out-arc immediately following $a$ in $P$. Clearly, $P_v$ is
a bijection from $I_v$ onto $O_v$.

Let $P$ and $Q$ be two Eulerian circuits of $D$, which may be equal.
Then $P_v^{-1}Q_v$ is a permutation of $I_v$. Let $\tour(D)$ denote the set of Eulerian circuits of $D$.
For $P,Q\in\tour(D)$, the \emph{parity defect} of the
pair $(P,Q)$ is defined by
\begin{equation}\label{e:def}
 \xi(P,Q)=\big|\{v\in V(D):
 \sgn(P_v^{-1}Q_v)\ne(-1)^{d_v-1}\}\big|.
\end{equation}
The \emph{parity defect} of $D$ is defined by
\[
       \defect=\min_{P,Q\in\tour(D)}\xi(P,Q).
\]
The sign $(-1)^{d_v-1}$ is the sign of a cycle of length $d_v$.

\begin{figure}[htbp]
\centering
\begin{tikzpicture}[>=Stealth,thick,every node/.style={font=\small},
 vertex/.style={draw,circle,inner sep=2pt,fill=white}]
 \node[vertex] (u) at (0,1.55) {$0$};
 \node[vertex] (v) at (-2.35,-1.45) {$1$};
 \node[vertex] (w) at (2.35,-1.45) {$2$};
 \draw[->] (u) to[bend right=38] node[above left] {$a_1$} (v);
 \draw[->] (v) to node[above left,pos=.54] {$a_2$} (u);
 \draw[->] (u) to[bend left=25] node[right,pos=.68] {$a_5$} (v);
 \draw[->] (u) to[bend left=38] node[above right] {$a_3$} (w);
 \draw[->] (w) to node[above right,pos=.54] {$a_4$} (u);
 \draw[->] (w) to[bend left=25] node[left,pos=.32] {$a_7$} (u);
 \draw[->] (v) to node[below] {$a_6$} (w);
\end{tikzpicture}
\caption{The digraph $D$ in Examples~\ref{ex:zero} and~\ref{ex:two}.}
\label{f:first}
\end{figure}
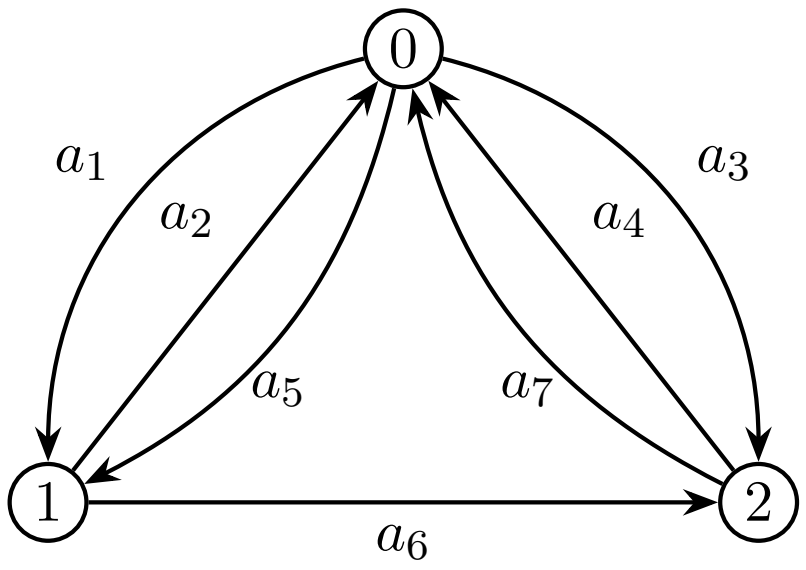

\begin{example}\label{ex:zero}
Let $D$ be the digraph in Figure~\ref{f:first}. We have
$a(D)=7$, $v(D)=3$ and $d_0=3$, $d_1=d_2=2$. Consider the
two Eulerian circuits
\[
 \begin{split}
 P&=(a_1\,a_2\,a_3\,a_4\,a_5\,a_6\,a_7),\\
 Q&=(a_1\,a_6\,a_4\,a_3\,a_7\,a_5\,a_2).
 \end{split}
\]
The in-arcs at $0$ are $a_2,a_4,a_7$. Their successors in $P$
are $a_3,a_5,a_1$, respectively, and their successors in $Q$
are $a_1,a_3,a_5$, respectively. For instance,
$P_0^{-1}Q_0(a_2)=P_0^{-1}(a_1)=a_7$. In this way we obtain
\[
 P_0^{-1}Q_0=(a_2\,a_7\,a_4),\quad
 P_1^{-1}Q_1=(a_1\,a_5),\quad
 P_2^{-1}Q_2=(a_3\,a_6).
\]
The signs of these three permutations are $1,-1,-1$, respectively.
Since each sign is equal to $(-1)^{d_v-1}$ at the corresponding
vertex $v$, we have $\xi(P,Q)=0$. Hence $\defect=0$.
\end{example}

\begin{example}\label{ex:two}
Let $D$ and $P$ be as in Example~\ref{ex:zero}. Take another
Eulerian circuit
\[
           Q'=(a_1\,a_2\,a_5\,a_6\,a_4\,a_3\,a_7).
\]
At $0$, the successors of $a_2$ and $a_4$ are interchanged,
whereas the successor of $a_7$ is unchanged. At $1$ the
successors are the same as in $P$, and at $2$ they are
interchanged. Thus
\[
 P_0^{-1}Q'_0=(a_2\,a_4)(a_7),\quad
 P_1^{-1}Q'_1=\mathrm{id},\quad
 P_2^{-1}Q'_2=(a_3\,a_6).
\]
The signs are now $-1,1,-1$, respectively. Only the vertices
$0$ and $1$ are counted in~\eqref{e:def}. Therefore
$\xi(P,Q')=2$, although $\defect=0$.
\end{example}

We have the following theorem for the maximum genus of a digraph. 
\begin{mainthm}\label{t:main}
Let $D$ be an Eulerian digraph.
Then the minimum number of faces of an embedding of $D$ is
$2+\defect$, and
\begin{equation}\label{e:genus}
           \gamma_M(D)=\frac{\beta(D)-1-\defect}{2}.
\end{equation}
Moreover, if $P,Q\in\tour(D)$ and $\xi(P,Q)=\defect$, then $D$
has a maximum genus embedding in which $P$ bounds the only $c$-face.
\end{mainthm}

\begin{remark}
By Theorem~\ref{t:main}, $D$ is upper-embeddable if and
only if $\defect\leq 1$. Equivalently, there exist two
Eulerian circuits $P$ and $Q$ such that
\[
    \sgn(P_v^{-1}Q_v)=(-1)^{d_v-1}
\]
for all but at most one vertex $v$ of $D$.
\end{remark}
\begin{example}
For the digraph $D$ in Figure~\ref{f:first}, we have $\beta(D)=5$
and $\defect=0$ by Example~\ref{ex:zero}. Thus
$\gamma_M(D)=(5-1-0)/2=2$.
\end{example}

The remainder of the paper is organized as follows.
In Section~\ref{s:transition}, we prove Theorem~\ref{t:main}
and derive a similar formula for the maximum genus of an
embedding with prescribed $c$-faces.
In Section~\ref{s:orient}, we apply these results to
vertex-amalgamations of Eulerian digraphs and show how the
maximum genus may depend on the choice of an Eulerian circuit
as a facial boundary. We then use two families of bracelet
digraphs to study the effect of reversing a directed cycle.
Finally, we conclude the paper with an open problem
in Section~\ref{s:conclusion}.

\section{The proof of Theorem \ref{t:main}}\label{s:transition}

\subsection{Alternating rotations and faces}

An \mdef{alternating rotation} $\sigma(v)$ at $v$ is a cyclic
permutation of the arc ends at $v$ in which the in-arcs and
out-arcs occur alternately. The collection of the rotations
$\sigma(v)$, $v\in V(D)$, is called an \mdef{alternating rotation
system} of $D$. Each such rotation system determines an embedding
of $D$, and conversely~\cite{BCMM}.
 
A \emph{directed circuit decomposition} of $D$ is a collection
of pairwise arc-disjoint directed circuits whose union is $D$.
In particular, an Eulerian circuit of $D$ is a directed
circuit decomposition consisting of a single circuit.
Let $P$ be such a decomposition.
For each vertex $v$ and each $a\in I_v$, let $P_v(a)$ be the
out-arc following $a$ in the circuit of $P$ containing $a$.
The bijections $P_v:I_v\longrightarrow O_v$ together determine
a permutation of $A(D)$ whose cycles are precisely the circuits
of $P$.
\Rtwo{We identify $P$ with this permutation throughout the paper.}
Conversely, any choice of such a bijection at each vertex
determines a decomposition of $A(D)$ into directed circuits.

\Rtwo{For any permutation $\pi$, let $c(\pi)$ denote the number
of cycles in its disjoint cycle decomposition, including fixed
points. Thus $c(P)$ is the number of circuits in $P$.
In particular, $c(P)=1$ if $P$ is an Eulerian circuit.}

For two such decompositions $P$ and $Q$, we define $\xi(P,Q)$
as in~\eqref{e:def}.
\Rtwo{At each vertex $v$, $P_v^{-1}Q_v$ is a permutation
of $I_v$.}

The following lemma is motivated by the permutation
representation of bi-Eulerian maps given by Chen and
Fang~\cite[Section~1.3]{CF}.

\begin{lemma}\label{l:rotation}
Let $P$ and $Q$ be two directed circuit decompositions of $D$.
Then $D$ admits an embedding in which the $c$-faces and the
$a$-faces are bounded by the circuits of $P$ and $Q$,
respectively, if and only if $P_v^{-1}Q_v$ is a $d_v$-cycle
for every $v\in V(D)$.
\end{lemma}

\begin{proof}

By the face-tracing rule, in an embedding with the prescribed
facial boundaries, each in-arc $a$ at $v$ must be immediately
followed by $P_v(a)$ in the rotation at $v$, and each out-arc
$b$ must be immediately followed by $Q_v^{-1}(b)$.
Here each arc stands for its corresponding end at $v$.
See Figure~\ref{f:rotation} for an illustration.

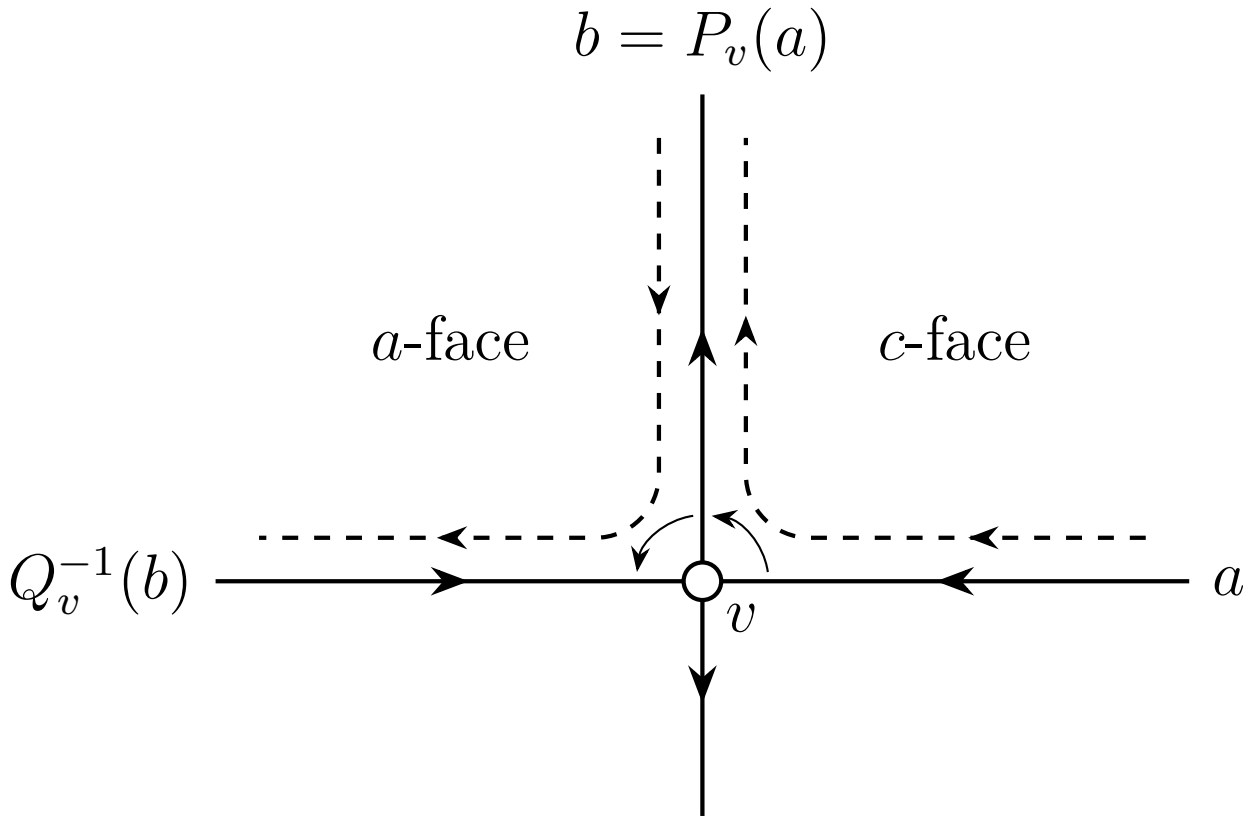
\begin{figure}[htbp]
\centering
\begin{tikzpicture}[
    >=Stealth,
    thick,
    scale=1.15,
    vertex/.style={circle,draw,fill=white,inner sep=2.5pt},
    directed/.style={
        decoration={markings,
        mark=at position 0.52 with
        {\arrow{Stealth[length=2.5mm]}}},
        postaction={decorate}},
    tracing/.style={
        dashed,
        decoration={markings,
        mark=at position 0.23 with
        {\arrow{Stealth[length=2mm]}},
        mark=at position 0.77 with
        {\arrow{Stealth[length=2mm]}}},
        postaction={decorate}}
]

\draw[directed] (2.8,0) -- (0,0);
\draw[directed] (0,0) -- (0,2.8);
\draw[directed] (-2.8,0) -- (0,0);
\draw[directed] (0,0) -- (0,-1.35);

\node[right] at (2.8,0) {$a$};
\node[above] at (0,2.8) {$b=P_v(a)$};
\node[left] at (-2.8,0) {$Q_v^{-1}(b)$};

\draw[tracing,rounded corners=12pt]
    (2.55,0.25) -- (0.25,0.25) -- (0.25,2.55);

\draw[tracing,rounded corners=12pt]
    (-0.25,2.55) -- (-0.25,0.25) -- (-2.55,0.25);

\node at (1.45,1.40) {$c$-face};
\node at (-1.45,1.40) {$a$-face};

\draw[->,thin] (8:0.38)
    arc[start angle=8,end angle=82,radius=0.38];
\draw[->,thin] (98:0.38)
    arc[start angle=98,end angle=172,radius=0.38];

\node[vertex] at (0,0) {};
\node[below right] at (0,0) {$v$};

\end{tikzpicture}
\caption{The face-tracing rule at $v$. The solid arrows
indicate the directions of the arcs, and the dashed arrows
indicate the directions in which the facial boundaries
are traced.}
\label{f:rotation}
\end{figure}

Let $\sigma(v)$ be the permutation of the arc-ends at $v$
determined by these two rules. Since $\sigma(v)$ alternates
between in-arcs and out-arcs, it is a $2d_v$-cycle if and only
if its square, restricted to $I_v$, is a $d_v$-cycle. Observe
that
\[
   \left.\sigma(v)^2\right|_{I_v}
   =Q_v^{-1}P_v=(P_v^{-1}Q_v)^{-1}.
\]
Thus $\sigma(v)$ is an alternating rotation at $v$ if and only
if $P_v^{-1}Q_v$ is a $d_v$-cycle.

Consequently, the permutations $\sigma(v)$, $v\in V(D)$,
form an alternating rotation system of $D$ if and only if
$P_v^{-1}Q_v$ is a $d_v$-cycle for every $v\in V(D)$.
By construction, the resulting embedding has the prescribed
facial boundaries.
\end{proof}

Since the sign of a permutation $\pi$ of $d_v$ letters
is $(-1)^{d_v-c(\pi)}$, we have
\[
   \sgn(P_v^{-1}Q_v)\ne(-1)^{d_v-1}
\]
if and only if $c(P_v^{-1}Q_v)$ is even.
Consequently, we have the following equivalent expression
for $\xi(P,Q)$:
\begin{equation}\label{e:even}
   \xi(P,Q)=
   \big|\{v\in V(D):c(P_v^{-1}Q_v)
   \text{ is even}\}\big|.
\end{equation}

The following lemma shows how to reduce the number of
cycles of a local permutation by two while keeping $P$
fixed and $Q$ an Eulerian circuit. 

\begin{lemma}\label{l:three}
Let $P$ be a directed circuit decomposition of $D$ and let $Q$
be an Eulerian circuit of $D$. If $c(P_v^{-1}Q_v)\geq 3$ for
some vertex $v$ of $D$, then $D$ has an Eulerian circuit $Q'$
such that
\[
   Q'_u=Q_u\quad (u\ne v),\qquad
   c(P_v^{-1}Q'_v)=c(P_v^{-1}Q_v)-2.
\]
\end{lemma}

\begin{proof}
Choose three in-arcs at $v$, one from each of three distinct
cycles of $P_v^{-1}Q_v$. Label them $a,b,c$ in the order in
which they occur along $Q$. We may let
$Q=(a\,A\,b\,B\,c\,C),$
where $A,B,C$ are possibly empty segments of $Q$.

Let $Q'_v=Q_v(a\,b\,c)$ and $Q'_u=Q_u$ for every $u\ne v$.
Then $Q'=(a\,B\,c\,A\,b\,C).$ Thus $Q'$ is an Eulerian circuit of $D$.

On the other hand, since $P_v^{-1}Q'_v=P_v^{-1}Q_v(a\,b\,c)$
and $a,b,c$ belong to three distinct cycles of $P_v^{-1}Q_v$,
multiplication on the right by $(a\,b\,c)$ joins these three
cycles into one and leaves all other cycles unchanged.
Consequently,
$c(P_v^{-1}Q'_v)=c(P_v^{-1}Q_v)-2.$
\end{proof}

\subsection{Proof of Theorem \ref{t:main}}

\begin{proof}
Consider an embedding of $D$ with $p$ $c$-faces and
$q$ $a$-faces. Denote by $P$ and $Q$ the corresponding
directed circuit decompositions of $D$, respectively. By Lemma~\ref{l:rotation}, $P_v^{-1}Q_v$ is a
$d_v$-cycle for each vertex $v$ of $D$. Thus
\[
   \sgn(P_v^{-1}Q_v)=(-1)^{d_v-1}
\]
for every $v\in V(D)$. It follows from~\eqref{e:def}
that $\xi(P,Q)=0$.

Suppose that $p\geq 2$. Since $D$ is connected, there exist
two circuits of $P$ passing through a common vertex $v$.
Let $a$ and $b$ be two in-arcs at $v$, one from each of
these two circuits. Multiplication of $P$ on the right
by $(a\,b)$ joins these two circuits into one, since
\[
    (a\,A)(b\,B)(a\,b)=(a\,B\,b\,A).
\]
Moreover, since
\[
   (P_v(a\,b))^{-1}Q_v=(a\,b)P_v^{-1}Q_v,
\]
this operation changes the sign of $P_v^{-1}Q_v$ and
leaves the signs at all other vertices unchanged.

Continuing this process, we obtain an Eulerian circuit $P_1$
of $D$ after $p-1$ interchanges. Similarly, we obtain an
Eulerian circuit $Q_1$ of $D$ from $Q$ after $q-1$
interchanges. Since $\xi(P,Q)=0$ and each transposition changes the
sign of the local permutation at exactly one vertex,
we have
\[
   \defect\leq \xi(P_1,Q_1)
   \leq (p-1)+(q-1)=p+q-2.
\]  
Therefore, $p+q\geq 2+\defect$.

Conversely, let $P$ and $Q$ be two Eulerian circuits of $D$
such that $\xi(P,Q)=\defect$. Keeping $P$ fixed, we may
assume, by repeated applications of Lemma~\ref{l:three},
that $P_v^{-1}Q_v$
consists of either one or two cycles for each vertex $v$
of $D$. Since each application of Lemma~\ref{l:three} preserves
the parity of the number of cycles, it follows
from~\eqref{e:even} that there are exactly $\defect$
vertices at which $P_v^{-1}Q_v$ consists of two cycles.  

At each such vertex $v$, choose two in-arcs $a$ and $b$
belonging to distinct cycles of $P_v^{-1}Q_v$. Let
$Q'=Q(a\,b)$. If
\[
       P_v^{-1}Q_v=(a\,X)(b\,Y),
\]
then
\[
\begin{aligned}
 P_v^{-1}Q'_v
 &=P_v^{-1}Q_v(a\,b)\\
 &=(a\,X)(b\,Y)(a\,b)\\
 &=(a\,Y\,b\,X).
\end{aligned}
\]
Thus the two cycles of $P_v^{-1}Q_v$ are merged into
one cycle.

We now consider the effect of this transposition on
the number of circuits of $Q$. If $a$ and $b$ belong
to the same circuit of $Q$, then this circuit is split
into two circuits, since
\[
    (a\,A\,b\,B)(a\,b)=(a\,B)(b\,A).
\]
Otherwise, the two circuits containing $a$ and $b$
are merged into one circuit, since
\[
    (a\,A)(b\,B)(a\,b)=(a\,B\,b\,A).
\]
In either case, we have
\[
                c(Q')\leq c(Q)+1.
\]

By applying the above operation successively to these
$\defect$ vertices, we obtain a decomposition $Q_2$ of
$A(D)$ into at most $1+\defect$ directed circuits such
that $P_v^{-1}(Q_2)_v$ is a $d_v$-cycle for each
$v\in V(D)$.

Note that $P$ remains an Eulerian circuit, whereas
$Q_2$ is not necessarily an Eulerian circuit.
By Lemma~\ref{l:rotation}, $P$ and $Q_2$ determine
an embedding of $D$ with one $c$-face and $c(Q_2)$
$a$-faces. Since
\[
       c(Q_2)\leq 1+\defect,
\]
this embedding has at most $2+\defect$ faces.


It follows from the first part of the proof that this
embedding has exactly $2+\defect$ faces and hence is a
maximum genus embedding of $D$. By Euler's formula,
we have
\[
           \gamma_M(D)=\frac{\beta(D)-1-\defect}{2}.
\]
This completes the proof.
\end{proof}

\begin{example}\label{ex:interchanges}
Let $D,P$ and $Q'$ be as in Example~\ref{ex:two}.
We illustrate the interchanges used in the proof of
Theorem~\ref{t:main}.

Recall that
\[
\begin{split}
 P&=(a_1\,a_2\,a_3\,a_4\,a_5\,a_6\,a_7),\\
 Q'&=(a_1\,a_2\,a_5\,a_6\,a_4\,a_3\,a_7).
\end{split}
\]
Since
\[
 P_0^{-1}Q'_0=(a_2\,a_4)(a_7),\quad
 P_1^{-1}Q'_1=(a_1)(a_5),\quad
 P_2^{-1}Q'_2=(a_3\,a_6),
\]
we have $\xi(P,Q')=2$. By Lemma~\ref{l:rotation},
$P$ and $Q'$ cannot bound the two faces of an embedding
of $D$.

Keeping $P$ fixed, we first multiply $Q'$ on the right
by the transposition $(a_1\,a_5)$ at vertex $1$. Then
\[
\begin{aligned}
 Q'(a_1\,a_5)
 &=(a_1\,a_2\,a_5\,a_6\,a_4\,a_3\,a_7)(a_1\,a_5)\\
 &=(a_1\,a_6\,a_4\,a_3\,a_7)(a_2\,a_5).
\end{aligned}
\]
Thus $Q'$ is split into two directed circuits.

 At vertex $0$, we have
\[
       P_0^{-1}Q'_0=(a_2\,a_4)(a_7).
\]
There are two transpositions, namely $(a_4\,a_7)$ and
$(a_2\,a_7)$, that join these two cycles into one.

First, we multiply $Q'(a_1\,a_5)$ on the right by
$(a_4\,a_7)$. Then
\[
\begin{aligned}
 R&=Q'(a_1\,a_5)(a_4\,a_7)\\
  &=(a_1\,a_6\,a_4\,a_3\,a_7)(a_2\,a_5)(a_4\,a_7)\\
  &=(a_1\,a_6\,a_4)(a_2\,a_5)(a_3\,a_7).
\end{aligned}
\]
Moreover,
\[
\begin{aligned}
 P_0^{-1}R_0
 &=(a_2\,a_4)(a_7)(a_4\,a_7)\\
 &=(a_2\,a_4\,a_7).
\end{aligned}
\]
In this case,
\[
 P_0^{-1}R_0=(a_2\,a_4\,a_7),\quad
 P_1^{-1}R_1=(a_1\,a_5),\quad
 P_2^{-1}R_2=(a_3\,a_6).
\]
By Lemma~\ref{l:rotation}, $P$ and $R$ determine an
embedding of $D$ with one $c$-face and three $a$-faces.
Since $\beta(D)=5$, this embedding has genus one.

If we interchange the successors of $a_2$ and $a_7$
instead, the two directed circuits are joined into
the Eulerian circuit
\[
       Q=(a_1\,a_6\,a_4\,a_3\,a_7\,a_5\,a_2)
\]
of Example~\ref{ex:zero}. Thus $P$ and $Q$ determine
an embedding of $D$ with one $c$-face and one $a$-face.
This embedding has genus two and hence is a maximum
genus embedding of $D$.
\end{example}

\begin{remark}For any two Eulerian circuits $P$
and $Q$, the permutation $P^{-1}Q$ of $A(D)$ is even, since $P$
and $Q$ are both cycles of length $a(D)$. Its restriction to $I_v$ is
$P_v^{-1}Q_v$. It follows that
\[
  1=\prod_{v\in V(D)}\sgn(P_v^{-1}Q_v)=(-1)^{\beta(D)-1+\xi(P,Q)}.
\]
In particular, $\defect\equiv\beta(D)-1\pmod 2$.
\end{remark}

\subsection{Embeddings with given \texorpdfstring{$c$}{c}-faces}

Let $P$ be a prescribed decomposition of $A(D)$ into directed
circuits. Denote by $\gamma_M(D\mid P)$ the maximum genus of an
embedding of $D$ whose $c$-faces are precisely the circuits of $P$.

\begin{cor}\label{c:relative}
Let $P$ be a directed circuit decomposition of $D$ and let
$\xi(P)=\min_{Q\in\tour(D)}\xi(P,Q)$.
Then the minimum number of $a$-faces among all embeddings
of $D$ whose $c$-faces are bounded by the circuits of $P$
is $1+\xi(P)$. Consequently,
\[
   \gamma_M(D\mid P)=\frac{\beta(D)-c(P)-\xi(P)}{2}.
\]
\end{cor}

\begin{proof}
Let $\sigma$ be an embedding of $D$ with the prescribed
$c$-faces and $q$ $a$-faces. Denote by $Q_0$ the directed
circuit decomposition corresponding to the $a$-faces.
By Lemma~\ref{l:rotation}, we have
\[
    c\bigl(P_v^{-1}(Q_0)_v\bigr)=1
\]
for every $v\in V(D)$. It follows from~\eqref{e:even}
that $\xi(P,Q_0)=0$.

As in the proof of Theorem~\ref{t:main}, we can merge the
$q$ circuits of $Q_0$ into an Eulerian circuit $Q$ of $D$
by $q-1$ interchanges. Since each interchange changes the
sign at only one vertex, we have
\[
   \xi(P)\leq \xi(P,Q)\leq q-1.
\]
Thus $q\geq 1+\xi(P)$.

Conversely, let $Q$ be an Eulerian circuit of $D$ such that
$\xi(P,Q)=\xi(P)$. Since Lemma~\ref{l:three} holds for any
directed circuit decomposition $P$ of $D$, we may apply the
same procedure as in the second part of the proof of
Theorem~\ref{t:main}, keeping $P$ fixed. In this way, we
obtain an embedding of $D$ with the prescribed $c$-faces
and at most $1+\xi(P)$ $a$-faces.

Therefore, the minimum number of $a$-faces is $1+\xi(P)$.
The result follows from Euler's formula.
\end{proof}

It follows from Theorem~\ref{t:main} that
\[
       \gamma_M(D)=\max_{P\in\tour(D)}\gamma_M(D\mid P).
\]
When $P$ is an Eulerian circuit, we may take $Q=P$ in the
definition of $\xi(P)$. If $\ell$ vertices of $D$ have even
outdegree, then $\xi(P,P)=\ell$. This gives the bound of
$\ell+1$ on the minimum number of $a$-faces obtained by
Ellingham and Ellis-Monaghan~\cite{EE}.

\section{Some applications}\label{s:orient}

\subsection{Vertex-amalgamations}\label{s:amalg}

Zhu and Chen~\cite{ZC} studied the maximum genus of vertex-amalgamations
of Eulerian digraphs. We use~\eqref{e:def} to express this genus in
terms of the signs of the local permutations.

\begin{cor}\label{c:amalg}
Let $D_1,D_2,\ldots,D_k$ be mutually disjoint connected Eulerian
digraphs, each having at least one arc. Let $D$ be obtained by
identifying $v_i\in V(D_i)$, $1\leq i\leq k$, to a vertex $v$.
Denote by $s$ the number of indices $i$ for which there exist two
Eulerian circuits $P_i,Q_i$ of $D_i$ such that $\xi(P_i,Q_i)=\xi_{D_i}$
and $\sgn((P_i)_{v_i}^{-1}(Q_i)_{v_i})\ne(-1)^{d_{v_i}-1}$. Then
\begin{equation}\label{e:amalg}
 \gamma_M(D)=\sum_{i=1}^k\gamma_M(D_i)
             +\left\lfloor\frac{k-1+s}{2}\right\rfloor .
\end{equation}
\end{cor}

\begin{proof}
Let $P$ be an Eulerian circuit of $D$. Each time $P$ leaves $D_i$,
it must return to $D_i$ at $v$. Hence, on deleting from $P$ all the
arcs outside $D_i$, we obtain an Eulerian circuit of $D_i$.
Conversely, by joining an Eulerian circuit of each $D_i$ at $v$, we
obtain an Eulerian circuit of $D$. In both cases the pairings at
the vertices other than $v$ remain unchanged.

For a pair of Eulerian circuits of $D_i$, count the vertices
other than $v_i$ counted in $\xi(P_i,Q_i)$. If $i$ is counted in $s$,
the minimum of this number is $\xi_{D_i}-1$. Otherwise it is
$\xi_{D_i}$. Indeed, in the latter case a pair for which $v_i$
is counted in $\xi(P_i,Q_i)$ has $\xi(P_i,Q_i)\geq\xi_{D_i}+1$.
Joining the circuits as above, we see that the minimum number of
vertices other than $v$ counted in $\xi(P,Q)$ is
\[
                  t=\sum_{i=1}^k\xi_{D_i}-s.
\]
It follows that $t\leq\defect\leq t+1$. Since
$\defect\equiv\beta(D)-1\pmod 2$, we have
\[
 \gamma_M(D)=\left\lfloor\frac{\beta(D)-1-t}{2}\right\rfloor .
\]
Substituting
$\beta(D)=\sum_{i=1}^k\beta(D_i)$
in this equality and applying Theorem~\ref{t:main} to each $D_i$,
we obtain~\eqref{e:amalg}.
\end{proof}

In particular, for $k=2$, we have
$\gamma_M(D)=\gamma_M(D_1)+\gamma_M(D_2)+1$ if and only if at least
one of the two indices is counted in $s$.

If $d_{v_i}=1$, then $v_i$ is never counted in $\xi(P_i,Q_i)$.
Thus $s=0$ whenever $d_{v_i}=1$ for every $i$.

\subsection{Fixing an Eulerian circuit}\label{s:mixed}
In the following examples we also represent an Eulerian circuit as a
cyclic sequence of vertices. Each vertex is followed by the head
of the corresponding out-arc, and the last vertex is followed by
the first.

\begin{example}
Let $D$ be the digraph given by the Eulerian circuit
\[
                       C=0101023032.
\]
We show that $\gamma_M(D\mid C)=2$ and $\gamma_M(D)=3$.
\end{example}

\begin{proof}
We have $d_0=4$, $d_1=d_2=d_3=2$ and $\beta(D)=7$. Label the arcs
$a_1,a_2,\ldots,a_{10}$ in the order in which they occur along
$C$, as shown in Figure~\ref{f:example}.

\begin{figure}[htbp]
\centering
\begin{tikzpicture}[>=Stealth,thick,every node/.style={font=\small},
 vertex/.style={draw,circle,inner sep=2pt,fill=white}]
 \node[vertex] (u) at (0,0) {$0$};
 \node[vertex] (v) at (-4.15,0) {$1$};
 \node[vertex] (w) at (3.55,1.85) {$2$};
 \node[vertex] (z) at (3.55,-1.85) {$3$};
 \draw[->] (u) to[bend right=42] node[above] {$a_1$} (v);
 \draw[->] (v) to[bend left=14] node[above] {$a_2$} (u);
 \draw[->] (u) to[bend left=14] node[below] {$a_3$} (v);
 \draw[->] (v) to[bend right=42] node[below] {$a_4$} (u);
 \draw[->] (u) to[bend left=15] node[above left] {$a_5$} (w);
 \draw[->] (w) to[bend left=15] node[below right] {$a_{10}$} (u);
 \draw[->] (w) to[bend left=15] node[right] {$a_6$} (z);
 \draw[->] (z) to[bend left=15] node[left] {$a_9$} (w);
 \draw[->] (z) to[bend left=15] node[below left] {$a_7$} (u);
 \draw[->] (u) to[bend left=15] node[above right] {$a_8$} (z);
\end{tikzpicture}
\caption{The digraph $D$ with $C=(a_1\,a_2\,\cdots\,a_{10})$.}
\label{f:example}
\end{figure}
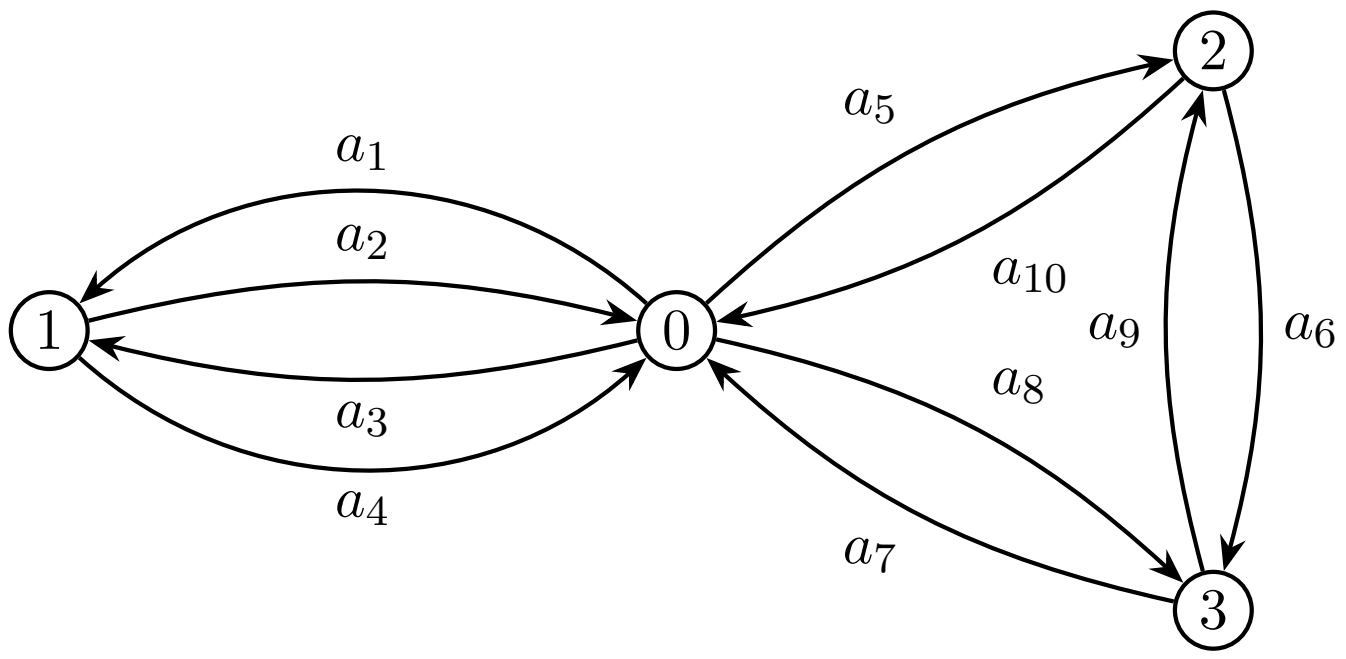

Let $R$ be an Eulerian circuit of $D$. If $R_2\ne C_2$ and
$R_3\ne C_3$, then $R_2(a_9)=a_6$ and $R_3(a_6)=a_9$.
Thus $(a_6\,a_9)$ is a cycle of $R$, a contradiction.
Hence $R_v=C_v$ at $2$ or $3$. Since $d_2=d_3=2$, at least
one of these vertices is counted in $\xi(C,R)$. Since $\beta(D)$ is odd,
$\xi(C,R)$ is even. Thus $\xi(C)\geq 2$.

Consider the following two Eulerian circuits of $D$:
\[
\begin{split}
 P&=(a_1\,a_2\,a_3\,a_4\,a_5\,a_6\,a_9\,a_{10}\,a_8\,a_7),\\
 Q&=(a_1\,a_4\,a_5\,a_{10}\,a_8\,a_9\,a_6\,a_7\,a_3\,a_2).
\end{split}
\]
We obtain $P$ from $C$ by interchanging the successors of
$a_7$ and $a_{10}$ at $0$ and those of $a_6$ and $a_8$ at $3$.
Thus only $1$ and $2$ are counted in $\xi(C,P)$. It follows that $\xi(C)=2$.
By Corollary~\ref{c:relative}, the minimum number of $a$-faces is
three when $C$ bounds the only $c$-face. Hence
$\gamma_M(D\mid C)=2$.

At each of the vertices $1,2,3$, the successors of the two in-arcs
are interchanged in passing from $P$ to $Q$. At $0$, we have
\[
    P_0^{-1}Q_0=(a_2\,a_7)(a_4)(a_{10}).
\]
Thus $\xi(P,Q)=0$, and Theorem~\ref{t:main} gives
$\gamma_M(D)=3$.

The last permutation has the required sign but has three cycles.
Since $a_{10},a_2,a_4$ occur in this cyclic order along $Q$,
we may replace $Q_0$ by $Q_0(a_{10}\,a_2\,a_4)$ as in
Lemma~\ref{l:three}. The resulting circuit is Eulerian, and
the permutation at $0$ becomes
\[
 (a_2\,a_7)(a_{10}\,a_2\,a_4)=(a_{10}\,a_7\,a_2\,a_4).
\]
By Lemma~\ref{l:rotation}, the two circuits now bound the two
faces of a maximum genus embedding of $D$.
\end{proof}

\Needspace{10\baselineskip}
\subsection{Bracelet digraphs}\label{s:example}

Let $n\geq 2$. Following ~\cite{CGH},
let $BB_{2n}$ and $UB_{2n}$ denote the bidirectional and
unidirectional bracelets on $2n$ vertices, respectively.
Both are obtained from a directed $2n$-cycle by adding a second
copy of each arc, in the opposite direction for $BB_{2n}$ and
in the same direction for $UB_{2n}$. Thus reversing one of the
two directed Hamiltonian cycles of $BB_{2n}$ gives $UB_{2n}$.

\begin{prop}\label{p:bracelets}
For every integer $n\geq 2$, we have
\[
   \xi_{BB_{2n}}=2n-2,\qquad \xi_{UB_{2n}}=0.
\]
Consequently,
\[
   \gamma_M(BB_{2n})=1,\qquad \gamma_M(UB_{2n})=n.
\]
\end{prop}

\begin{proof}
Since $d_v=2$ at each vertex of either digraph, a vertex $v$
is counted in $\xi(P,Q)$ if and only if $P_v=Q_v$.

Consider the decomposition of $BB_{2n}$ into $2n$ directed
digons. Any Eulerian circuit is obtained by interchanging the
successors at a subset of the vertices. This subset contains
at least $2n-1$ vertices, since each interchange reduces the
number of circuits by at most one. Interchanging the successors at all $2n$ vertices gives the
two oppositely directed Hamiltonian cycles. Thus every Eulerian circuit
retains the original pairing at exactly one vertex. This can
be any vertex $v$, since we may start at $v$ and traverse the
two Hamiltonian cycles in succession. Hence $\xi(P,Q)\geq 2n-2$
for any two Eulerian circuits $P$ and $Q$, with equality when
they retain the original pairing at distinct vertices. It follows
that $\xi_{BB_{2n}}=2n-2$.

Now let $P=(a_1\,a_2\,\cdots\,a_{4n})$ be an Eulerian circuit
of $UB_{2n}$. The two in-arcs at each vertex occur $2n$ positions
apart in $P$. Interchanging their successors at every vertex
gives a permutation $Q$ with
\[
       Q(a_i)=a_{i+2n+1},
\]
where the subscripts are taken modulo $4n$. Since
$\gcd(4n,2n+1)=1$, $Q$ is an Eulerian circuit. Thus
$\xi(P,Q)=0$ and $\xi_{UB_{2n}}=0$.

Both digraphs have Betti number $2n+1$. The two formulas for
the maximum genus now follow from Theorem~\ref{t:main}.
\end{proof}

The formula for $\gamma_M(BB_{2n})$ was obtained by
Bonnington et al.~\cite[Proposition~2.5]{BCMM}.
Since $\gamma_M(UB_{2n})-\gamma_M(BB_{2n})=n-1$, taking
$n=k+1$ shows that reversing a single directed cycle can
increase the maximum genus by any prescribed integer $k\geq 1$.

For $n=2$, the digraphs $BB_4$ and $UB_4$ have Eulerian circuits
\[
               C_1=01230321,\qquad C_2=01230123,
\]
respectively. 
The maximum genera are $1$ and $2$, respectively. The embedding
of $UB_4$ in ~\cite[Figure~2]{ZC25} has four faces
and hence genus one.

\section{Concluding remarks}\label{s:conclusion}

For a graph $G$, Xuong's formula involves the number of odd
components of $G-E(T)$. For a digraph $D$, Theorem~\ref{t:main}
expresses the maximum genus in terms of the signs of the
permutations $P_v^{-1}Q_v$.

In an Eulerian digraph, as many arcs enter a vertex set as
leave it. Since $BB_{2n}$ and $UB_{2n}$ have the same underlying
graph, the number of arcs leaving any given vertex set is the
same in both digraphs. By Proposition~\ref{p:bracelets}, their
maximum genera differ by $n-1$. Thus knowing the number of arcs
leaving each vertex set does not suffice to determine the
maximum genus.
In view of Problem~\ref{q:split}, we ask the following question.

\begin{prob}
Can $\gamma_M(D)$ be expressed directly in terms of cuts or
components of subdigraphs of $D$?
\end{prob}

\section*{Declaration of Generative AI Use}

The author used AI systems  to explore mathematical ideas,
verify calculations, and improve the language and presentation of the manuscript. The author takes
full responsibility for the content of the manuscript.

\end{document}